\documentclass[11pt,a4paper]{article}

\usepackage[T1]{fontenc}
\usepackage[dvipsnames]{xcolor}
\usepackage[utf8]{inputenc}
\usepackage{lmodern}
\usepackage{amsmath,amssymb,amsthm,mathtools}
\usepackage[margin=2.7cm]{geometry}
\usepackage{enumitem}
\usepackage{xspace}
\usepackage{fancyhdr}
\usepackage[hyphens]{url}
\usepackage[colorlinks=true,linkcolor=blue!50!black,citecolor=green!35!black,urlcolor=blue!50!black,
  pdftitle={Lenglart domination, Hilbert-valued BDG inequalities, and quantitative truncated variation under instant enforcement},
  pdfkeywords={model-free martingales, instant enforcement, Lenglart inequality, BDG inequality, truncated variation}]{hyperref}
\usepackage[capitalise,nameinlink]{cleveref}

\numberwithin{equation}{section}
\setlist{itemsep=2pt,topsep=4pt}

\theoremstyle{plain}
\newtheorem{theorem}{Theorem}[section]
\newtheorem{proposition}[theorem]{Proposition}
\newtheorem{lemma}[theorem]{Lemma}
\newtheorem{corollary}[theorem]{Corollary}
\theoremstyle{definition}
\newtheorem{definition}[theorem]{Definition}
\newtheorem{assumption}{Assumption}

\theoremstyle{remark}
\newtheorem{remark}[theorem]{Remark}
\newtheorem{example}[theorem]{Example}
\crefname{assumption}{Assumption}{Assumptions}

\newcommand{\E}{\mathcal{E}}
\newcommand{\M}{\mathcal{M}}
\newcommand{\Cc}{\mathcal{C}}
\newcommand{\tC}{\widetilde{\mathcal{C}}}
\newcommand{\F}{\mathcal{F}}
\newcommand{\G}{\mathcal{G}}
\newcommand{\Nn}{\mathcal{N}}
\newcommand{\Pp}{\mathcal{P}}
\newcommand{\R}{\mathbb{R}}
\newcommand{\Q}{\mathbb{Q}}

\newcommand{\Hs}{\mathsf{H}}
\newcommand{\wie}{w.i.e.\@\xspace}
\newcommand{\TV}{\mathrm{TV}}
\newcommand{\Var}{\mathrm{Var}}
\newcommand{\Cov}{\mathrm{Cov}}
\newcommand{\one}{\mathbf{1}}
\newcommand{\dd}{\,\mathrm{d}}
\newcommand{\ip}[2]{\langle #1,#2\rangle}
\newcommand{\norm}[1]{\lVert #1\rVert}
\newcommand{\doi}[1]{\href{https://doi.org/#1}{doi:#1}}

\begin{document}

\title{Lenglart domination, Hilbert-valued BDG inequalities,\\
and quantitative truncated variation\\ under instant enforcement}
\author{W. M. Bednorz, R. M. \L{}ochowski}
\date{December 2026}
\maketitle
\thispagestyle{empty}

\begin{abstract}
We work with the outer expectation of processes and the class $\Cc$ of
nonnegative supermartingales introduced by \L{}ochowski for continuous
model-free martingales under instant enforcement. Our main tool is the
construction of explicit, regularized martingale gains, which lets probabilistic
domination arguments be carried out as genuine superhedges. We obtain:
\begin{enumerate}[label=(\roman*),leftmargin=2em]
\item a Lenglart inequality $\E F(U^*)\le \frac{b^{-b}}{1-b}\,\E F(A)$ under the
  pathwise domination $0\le U\le A+N$, where $A$ is continuous and increasing,
  $N$ is a model-free martingale and $xF'(x)\le bF(x)$ with $b<1$;
\item under the identity $U=A+N$, a matching reverse comparison; for
  $0<r<1$,
  \(
    r^{r}\,\E A^{r}\le \E (U^{*})^{r}\le \frac{r^{-r}}{1-r}\,\E A^{r},
  \)
  which supplies the BDG inequalities for exponents below the range treated
  previously;
\item BDG inequalities for strongly continuous separable Hilbert-valued
  martingales, for every exponent $p>0$, with constants independent of the
  dimension;
\item for the truncated variation, a decomposition
  $c\,\TV^c(X)=[X]+M^c-R^c$, where $M^c$ is a model-free martingale with
  $[M^c]\le c^2[X]$ and $0\le R^c\le 3c^2/4$. This gives quantitative
  outer-moment bounds, a two-sided comparison of superhedging costs and a
  simultaneous rate $o(c^\alpha)$, $\alpha<1$, for all scales; an analogous
  identity holds for adapted continuous tolerances.
\end{enumerate}
A completion of the canonical filtration under a family of local-martingale
laws verifies the measurability hypothesis; we explain why literal triviality of
the initial $\sigma$-field must then be replaced by deterministic initial prices
and capitals. Explicit examples, built from one basic asset (or two, when the
quadratic-variation clock is prescribed), give infinite-dimensional
martingales and show that the outer expectation is nonlinear. No
martingale-measure duality and no linearity of the outer expectation is used.
\end{abstract}



\tableofcontents

\section{Introduction}\label{sec:intro}

In \cite{Lo23}, \L{}ochowski constructs an outer expectation $\E$ that acts on
\emph{processes} rather than only on terminal random variables. Its null
properties are exactly the instantly blockable ones, in the sense of Shafer and
Vovk~\cite{SV19}. Within that framework \cite{Lo23} establishes quadratic
variation, an It\^o isometry, scalar BDG inequalities for $p\ge1$, a stochastic
integral and the locally uniform convergence of normalized truncated variation.
We retain this framework and its enlarged class $\Cc$ of nonnegative
supermartingales throughout.

\paragraph{The technical issue.}
Many classical arguments do not transfer directly to $\E$. Taking expectations
of stopped martingales, applying a layer-cake formula to an outer expectation,
or verifying an inequality under every martingale measure does not, by itself,
produce a superhedge. The approach taken here is to keep the stopped martingale
terms and to combine them \emph{before} superhedging into a single gain with a
bounded, continuous, monotone integrand. Every inequality is then of the form
\begin{equation}\label{eq:intro-pattern}
  Y\le c\,Z+L+\eta \quad\text{with instant enforcement},\qquad L\in\M,\ L_0=0,
\end{equation}
and \cref{lem:transfer} converts it into $\E Y\le c\,\E Z+\eta$.

\subsection{Main results}

\begin{enumerate}[label=\textbf{(\Alph*)},leftmargin=2.2em]
\item \emph{Upper Lenglart domination} (\cref{thm:upper}). If $0\le U\le A+N$
  with instant enforcement, $A$ continuous and increasing and $N\in\M$, then
  for every increasing $F$ with $xF'(x)\le bF(x)$, $0<b<1$,
  \[
    \E F(U^*)\le \frac{b^{-b}}{1-b}\,\E F(A),
  \]
  witnessed by an explicit martingale gain. Concavity of $F$ is not required.

\item \emph{Reverse comparison} (\cref{thm:reverse,cor:powers}). If
  $U=A+N$ and $F$ is concave with $a\le xF'/F\le b$, then
  $a^{b}\,\E F(A)\le \E F(U^*)$. For powers this gives the low-exponent
  BDG inequalities, $0<p<2$, missing from \cite{Lo23}.

\item \emph{Dimension-free Hilbert-valued BDG} (\cref{thm:hilbert}). For a
  strongly continuous martingale $M$ in a separable Hilbert space with trace
  quadratic variation $Q$,
  $c_p\,\E Q^{p/2}\le \E (M^*)^p\le C_p\,\E Q^{p/2}$ for every $p>0$, with
  $c_p,C_p$ independent of the space. \Cref{prop:construct} gives a summable
  coordinate-bracket criterion that produces such martingales.

\item \emph{Quantitative truncated variation} (\cref{thm:tv,cor:rate,thm:adaptive}).
  The play operator gives $c\,\TV^c(X)=[X]+M^c-R^c$ with $[M^c]\le c^2[X]$ and
  $0\le R^c\le 3c^2/4$. Consequently
  $\E\big((c\,\TV^c(X)-[X])^*\big)^p=O(c^{p})$, the superhedging costs of
  $c\,\TV^c(X)$ and $[X]$ differ by at most $3c^2/4$, and
  $c\,\TV^c(X)-[X]=o(c^\alpha)$ locally uniformly for all $\alpha<1$ on a single
  instantly enforceable set.
\end{enumerate}

The upper theorem needs only the domination $U\le A+N$; the reverse theorem
needs the identity $U=A+N$, and \cref{rem:reverse-false} shows this cannot be
relaxed. Both proofs produce explicit regularized gains.

\subsection{Relation to earlier work}

The constants in the power comparisons are those of classical Lenglart
domination and its monotone form; see Geiss and Scheutzow~\cite{GS21}.
Deterministic (pathwise) gains also underlie the approach of Beiglb\"ock and
Siorpaes~\cite{BS15} to the BDG inequality and its applications~\cite{Si18}. The
present statements concern the realization of such arguments inside the process
outer expectation of~\cite{Lo23}; no claim of optimality of BDG constants is
made. Model-free Hilbert-space integration for typical paths appears in Bartl,
Kupper and Neufeld~\cite{BKN19}; our statements use the class of~\cite{Lo23}.

For truncated variation we use the deterministic play operator
of~\cite{LG15} and, for moving tolerances, the Skorokhod map in a
time-dependent interval of Burdzy, Kang and Ramanan~\cite{BKR09}. The closest
classical antecedent of the play decomposition is \cite[equations
(4.52)--(4.54)]{LG14}; classical convergence of normalized truncated variation
for semimartingales and diffusions is in~\cite{LM13}. What is new here is
membership of the error term in the model-free martingale class, the bracket
bound, quantitative outer-moment estimates and the signed comparison of
superhedging costs.

\subsection{Organization}

\Cref{sec:framework} fixes conventions, lists the facts imported
from~\cite{Lo23} and develops the integration tools used later (bounded
finite-variation integrands, continuous integrands, and finite-variation
perturbations). \Cref{sec:canonical} shows that the measurability hypothesis
holds in a canonical model completed by a family of local-martingale laws,
discusses the initial $\sigma$-field, and proves that $\E$ is nonlinear already
for one asset. \Cref{sec:upper,sec:reverse} contain the Lenglart inequalities,
\cref{sec:hilbert} the Hilbert-valued BDG inequalities,
\cref{sec:tv,sec:adaptive} the truncated-variation results, and
\cref{sec:examples} explicit infinite-dimensional examples.
\Cref{sec:scope} lists what is not proved.

The proofs are complete relative to the scalar framework and the
quadratic-variation results of~\cite{Lo23}. They do not identify the class $\Cc$
with the smaller Shafer--Vovk class $\tC$.

\section{Framework and integration tools}\label{sec:framework}

\subsection{Conventions and imported scalar facts}\label{subsec:conventions}

Let $(\Omega,\F,\mathbb F)$, $\mathbb F=(\F_t)_{t\ge0}$, carry finitely many
adapted basic prices $S^1,\dots,S^d$, continuous on every path and with
deterministic starting values. Simple strategies are those
of~\cite[Section~1.1]{Lo23}: their initial capitals are deterministic, their
sequences of stopping times are proper, and their holdings at each trade are
globally bounded and measurable at that stopping time. We do \emph{not} require
$\F_0=\{\emptyset,\Omega\}$, and we do not assume right-continuity of the
filtration unless this is stated explicitly.

\begin{assumption}[Projection hypothesis]\label{ass:P}
For every instantly blockable $B\subseteq[0,\infty)\times\Omega$ and every
$t\ge0$, the projection of $B\cap([0,t]\times\Omega)$ onto $\Omega$ belongs to
$\F_t$.
\end{assumption}

This is the hypothesis called Assumption~A in~\cite{Lo23}; we use a different
label to avoid a clash with the increasing process $A$ below.

Let $\Cc$ be the smallest class that contains the nonnegative simple capital
processes, is closed under pointwise lower limits, and is closed under addition
of a simple capital process whenever the sum is nonnegative. For a nonnegative
generalized process $Y$ set
\begin{equation}\label{eq:outer}
  \E Y=\inf\bigl\{S_0:\ S\in\Cc,\ S_t(\omega)\ge Y_t(\omega)\text{ for every }(t,\omega)\bigr\}.
\end{equation}
The martingale class $\M$ is the smallest class containing the simple capital
processes and closed under locally uniform convergence with instant
enforcement.

\begin{remark}[Initial information]\label{rem:initial}
The operations defining $\Cc$ preserve deterministic initial values, possibly
$+\infty$. No instantly blockable property contains a pair $(0,\omega)$, since an
enforcing process starts from the finite value one. Consequently, locally
uniform convergence with instant enforcement forces convergence of the initial
values at every $\omega$, and the construction of $\M$ also preserves
deterministic initial values. The arguments below use only these facts and the
prescribed initial prices; they do not require every $\F_0$-measurable variable
to be constant. In particular, bounded initial holdings and the initial values of
general adapted integrands may be random.
\end{remark}

\paragraph{Path statements.}
A path statement holds \emph{with instant enforcement} (\wie) if the property of
$(t,\omega)$ asserting the statement on the whole initial interval $[0,t]$ is
instantly enforceable.  We call such an interval \emph{a good interval}
for the statement. Every domination assumed below is understood in this
initial-interval sense.  A pointwise assertion at $(t,\omega)$ alone
need not give an assertion about earlier times. 
Quantities may be modified on instantly blockable
exceptional sets, as allowed by \cref{ass:P}. A process defined only on an
instantly enforceable set is extended by a finite adapted value elsewhere; none
of the estimates below depends on the extension. Running maxima used as trading
coefficients are represented by the supremum over rational times and the current
endpoint; this is adapted and agrees with the actual maximum on good continuous
prefixes. Bounded coefficients are extended within their deterministic bounds on
exceptional histories.

We write $Y^*_t=\sup_{s\le t}|Y_s|$ and $Y^\tau_t=Y_{t\wedge\tau}$. Every outer
expectation acts on the displayed \emph{time process}: a horizon $T$ is
implemented by stopping at $T$, and a terminal variable is never silently
regarded as a process that is constant in time.

\paragraph{Imported facts.}
We use the following results of~\cite{Lo23}.
\begin{enumerate}[label=(F\arabic*),leftmargin=2.6em]
\item\label{F:outer} $\E$ is monotone, positively homogeneous, countably
  subadditive on nonnegative processes, and satisfies Fatou's lemma.
\item\label{F:vector} Martingales have continuous real paths on initial
  intervals \wie The class $\M$ is a vector space, stable under stopping and
  simple integration \cite[Fact~2.5, Remark~2.13, Fact~2.9]{Lo23}.
\item\label{F:qv} For $X\in\M$ a continuous increasing quadratic variation $[X]$
  exists and $(X-X_0)^2-[X]\in\M$. Quadratic-variation sums converge along
  proper summably fine stopping-time partitions \cite[Proposition~4.3,
  Fact~4.5]{Lo23}.
\item\label{F:zero} If $X_0=0$ and $[X]=0$, then $X=0$ \wie
  \cite[Fact~4.6]{Lo23}.
\item\label{F:equal} Nonnegative processes differing by a zero-start martingale
  have equal outer expectations \cite[Remark~3.3]{Lo23}.
\item\label{F:BDG} Scalar BDG holds for $p\ge1$: $\E\big((X-X_0)^*\big)^p\le
  B_p\,\E[X]^{p/2}$ with the admissible constants
  \begin{equation}\label{eq:Bp}
    B_1=6,\qquad B_p=6^{p}(p-1)^{p-1}\quad(p>1),
  \end{equation}
  so that in particular $B_2=36$ \cite[Proposition~4.8]{Lo23}.
\item\label{F:simple} For a simple integrand $H$, $[H\cdot X]=\int H^2\dd[X]$
  \wie \cite[Fact~5.1]{Lo23}.
\item\label{F:transfer} If $Y\in\Cc$, $L\in\M$, $L_0=0$ and $Y+L\ge0$, then
  $\E(Y+L)\le Y_0$ \cite[Fact~2.11, Corollary~2.12]{Lo23}.
\end{enumerate}
We also use the hitting-time lemma \cite[Lemma~2.7]{Lo23}: under
\cref{ass:P}, the first entrance of a process with continuous paths \wie into a
closed set is a stopping time.

\begin{remark}[The role of \cref{ass:P}]\label{rem:roleP}
As already allowed in~\cite[Section~1.1]{Lo23}, \cref{ass:P} can be replaced by
the stopping-time and adapted-modification statements actually used, both in the
scalar construction of~\cite{Lo23} and in the present proofs. These include the
first exits of differences of approximating martingales in~\cite[Fact~2.11]{Lo23},
the level partitions for quadratic variation, norm and bracket localizations, and
the level times for continuous integrands; the exceptional-prefix modifications
must also remain adapted. Checking only the hitting times in the domination proof
would therefore not suffice. We keep \cref{ass:P} as a concise common hypothesis
and verify it in \cref{sec:canonical}. In any replacement framework the imported
facts, including the positivity-preserving transfer~\ref{F:transfer}, must be
justified under the replacement hypotheses. No minimal measurability axiom is
asserted here. The imported continuous scalar results use only deterministic
initial capitals and these stopping-time properties, so \cref{rem:initial}
permits the stated relaxation at time zero.
\end{remark}

\subsection{Elementary lemmas}

\begin{lemma}[Finite-variation martingales]\label{lem:fv}
A model-free martingale whose paths have locally finite variation \wie is
constant \wie
\end{lemma}

\begin{proof}
Let $L$ be such a martingale. Along summably fine partitions, on each good
compact interval $[0,t]$,
\[
  \sum_i(\Delta_iL)^2\le \max_i|\Delta_iL|\;\Var(L;[0,t])\longrightarrow0
\]
by uniform continuity. Thus $[L]=0$, and \ref{F:zero} applied to $L-L_0$ gives
the claim.
\end{proof}

\begin{lemma}[Transfer of a martingale gain]\label{lem:transfer}
Let $Y,Z\ge0$, $L\in\M$ with $L_0=0$, and $c,\eta\ge0$. If $Y\le cZ+L+\eta$
\wie, then $\E Y\le c\,\E Z+\eta$ (with the convention $0\cdot\infty=0$).
\end{lemma}

\begin{proof}
If $c=0$, replace $Z$ by $0$ in what follows. If $c>0$ and $\E Z=\infty$ there is
nothing to prove, so assume $\E Z<\infty$ and choose $S\in\Cc$ dominating $Z$. Use
a globally real adapted representative of $L$; this avoids undefined expressions
$\infty-\infty$. Choose $W\in\Cc$ with $W_0=1$ that is infinite on the exceptional
property. For $\delta>0$ the process $cS+\eta+\delta W+L$ is nonnegative
everywhere and dominates $Y$. By~\ref{F:transfer} its superhedging cost is at
most $cS_0+\eta+\delta$. Let $\delta\downarrow0$ and take the infimum over $S$.
\end{proof}

\begin{lemma}[Monotone convergence and summability]\label{lem:summable}
\begin{enumerate}[label=\textup{(\alph*)}]
\item If $0\le Y_n\uparrow Y$ \wie, then $\E Y_n\uparrow\E Y$.
\item If $W_n\ge0$ are nondecreasing in time and $\sum_n\E W_n<\infty$, then
  $\sum_nW_n<\infty$, and hence $W_n\to0$, \wie
\end{enumerate}
\end{lemma}

\begin{proof}
(a) follows from monotonicity and Fatou's lemma. For (b), countable
subadditivity gives $\E\sum_nW_n<\infty$. A finite-capital superhedge of the sum
is infinite wherever the sum is infinite; after rescaling, it shows that this
exceptional property is instantly blockable. Since the $W_n$ are nondecreasing in
time, finiteness at the current time implies finiteness on the whole initial
interval.
\end{proof}

\subsection{Bounded finite-variation integrands}

\begin{lemma}\label{lem:bv-integrand}
Let $N\in\M$ with $N_0=0$, and let $h$ be adapted, bounded by a deterministic
constant, and continuous with locally finite variation on initial intervals
\wie Then
\begin{equation}\label{eq:bv-integral}
  I_t=h_tN_t-\int_0^tN_s\dd h_s
\end{equation}
is a model-free martingale, denoted $\int h\dd N$. The integral against $\dd h$
is a pathwise Lebesgue--Stieltjes integral.
\end{lemma}

\begin{proof}
Integrate the left-endpoint values of $h$ on deterministic dyadic partitions of
mesh $2^{-n}$ against $N$. Each such gain belongs to $\M$. Summation by parts
bounds its uniform distance from~\eqref{eq:bv-integral} on a good interval $[0,T]$
by $\omega_N(2^{-n};[0,T])\,\Var(h;[0,T])$, where $\omega_N$ is the modulus of
continuity of $N$; this tends to zero. A measurable pointwise limit, extended off
the convergence set, and the closure of $\M$ under locally uniform convergence
\wie give the assertion.
\end{proof}

\begin{remark}\label{rem:bv-integrand}
The integrands used in \cref{sec:upper,sec:reverse} are nonnegative and
nonincreasing, with deterministic initial bounds. Their construction uses only
deterministic trading times and requires no right-continuity of the filtration.
\end{remark}

\subsection{Continuous integrands and finite-variation perturbations}
\label{subsec:continuous}

The truncated-variation results need integrals of continuous, but not
finite-variation, integrands. The following construction requires no
right-continuity of the filtration.

\begin{lemma}[Closure with a prescribed quadratic variation]\label{lem:closure}
Let $N^j\in\M$, $N^j_0=0$, and suppose that $N^j\to N$ and $[N^j]\to\Lambda$
locally uniformly \wie, where $\Lambda$ has continuous trajectories of locally
finite variation \wie Then $N\in\M$ and $[N]=\Lambda$ \wie
\end{lemma}

\begin{proof}
$N\in\M$ by the defining closure property of $\M$. By~\ref{F:qv},
$(N^j)^2-[N^j]\in\M$; locally uniform convergence of the squares and the same
closure property give $N^2-\Lambda\in\M$. Subtracting $N^2-[N]\in\M$ shows that
$\Lambda-[N]$ is a martingale of locally finite variation starting from zero, and
\cref{lem:fv} gives $\Lambda=[N]$ \wie Only countably many instantly
enforceable sets are intersected.
\end{proof}

\begin{lemma}[Bounded continuous integrands]\label{lem:cont-integral}
Let $X\in\M$, $Q=[X]$, and let $H$ be an adapted real process with $|H|\le K<\infty$
everywhere that is continuous \wie There is a martingale $I=H\cdot X$, $I_0=0$,
such that
\[
  [I]_t=\int_0^tH_s^2\dd Q_s\quad\text{\wie}
\]
The integral is linear in $H$ and agrees with the integral of~\cite[Section~5]{Lo23}
wherever the latter is defined.
\end{lemma}

\begin{proof}
Put $\delta_m=2^{-m}$, and let $(\tau^m_i)_{i\ge0}$, $\tau^m_0=0$, be the successive
level times of $H$ for a deterministic grid of mesh $\delta_m$. They are stopping
times by the hitting-time lemma. On every prefix on which $H$ is continuous only
finitely many of them occur, and the step process $H^m$ equal to $H_{\tau^m_i}$ on
$[\tau^m_i,\tau^m_{i+1})$ satisfies $|H^m-H|\le\delta_m$.

The full sequence need not be proper on exceptional histories. For each integer
$n$ we therefore use the finite-trade gain
\[
  I^{m,n}_t=\sum_{i=0}^{n-1}H_{\tau^m_i}\bigl(X_{t\wedge\tau^m_{i+1}}-X_{t\wedge\tau^m_i}\bigr),
\]
with zero coefficient at an infinite stopping time. Appending $+\infty$ after the
$n$th time gives a globally proper simple strategy with coefficients bounded by
$K$, so $I^{m,n}\in\M$ by~\ref{F:vector}. With $H^{m,n}$ the corresponding step
integrand, set to zero after $\tau^m_n$,~\ref{F:simple} gives
$[I^{m,n}]_t=\int_0^t(H^{m,n}_s)^2\dd Q_s$ \wie

For fixed $m$, on any good compact prefix, $I^{m,n}$ and its bracket do not
depend on $n$ once $\tau^m_n$ lies beyond the prefix. Denote the limits by $I^m$
and $\int(H^m)^2\dd Q$. By \cref{lem:closure}, $I^m\in\M$ and
$[I^m]=\int(H^m)^2\dd Q$ \wie The same argument applied to $I^{m,n}-I^{k,n}$, on the
common finite refinement of the two strategies, gives
\begin{equation}\label{eq:cauchy-bracket}
  [I^m-I^k]_t=\int_0^t(H^m_s-H^k_s)^2\dd Q_s\le(\delta_m+\delta_k)^2Q_t\quad\text{\wie}
\end{equation}

For an integer $v\ge1$ let $\rho_v=\inf\{t:Q_t\ge v\}$, a stopping time with
$Q_{\cdot\wedge\rho_v}\le v$ \wie By~\ref{F:BDG} with $p=1$
and~\eqref{eq:cauchy-bracket},
\[
  \E\bigl((I^m-I^{m+1})^*_{\cdot\wedge\rho_v}\bigr)\le6(\delta_m+\delta_{m+1})\sqrt v,
\]
which is summable in $m$. \Cref{lem:summable}(b) shows that
$\sum_m(I^m-I^{m+1})^*_{\cdot\wedge\rho_v}<\infty$ \wie, so $I^m_{\cdot\wedge\rho_v}$ is
locally uniformly Cauchy \wie Intersecting over integers $v$, and using that $Q$
is finite on good compact intervals, $I^m$ has a locally uniform limit $I\in\M$
\wie Moreover
\[
  \sup_{s\le t}\Bigl|\int_0^s(H^m_u)^2\dd Q_u-\int_0^sH_u^2\dd Q_u\Bigr|\le2K\delta_mQ_t,
\]
so \cref{lem:closure} gives the bracket identity.

The construction and the difference estimate work for any bounded adapted step
approximations that are locally finite on good prefixes and whose uniform errors
tend to zero summably. Comparing two such approximations through~\ref{F:zero}
proves independence of the grids and linearity; comparison with the step
approximations of~\cite[Section~5]{Lo23} proves consistency.
\end{proof}

\begin{remark}[Local boundedness]\label{rem:local-bdd}
The construction extends to adapted integrands that are continuous and locally
bounded \wie Apply \cref{lem:cont-integral} to the clipped processes
$H^{(K)}=(-K)\vee(H\wedge K)$. Before the first exit of $H$ from $[-K,K]$ the
bracket of the difference of two such integrals vanishes, so~\ref{F:zero}
identifies them there. The resulting consistent local integrals have a locally
uniform limit \wie, which belongs to $\M$.
\end{remark}

\begin{lemma}[Product and square identities with a BV perturbation]\label{lem:product}
Let $X\in\M$ and let $Y$ be adapted, continuous and locally of bounded variation
\wie Then, \wie,
\[
  X_tY_t-X_0Y_0=\int_0^tY_s\dd X_s+\int_0^tX_s\dd Y_s .
\]
In particular, if $Y_0=X_0$ and $Z=X-Y$, then
\begin{equation}\label{eq:square-BV}
  Z_t^2=2\int_0^tZ_s\dd X_s-2\int_0^tZ_s\dd Y_s+[X]_t\quad\text{\wie}
\end{equation}
All integrals against $Y$ are pathwise Lebesgue--Stieltjes integrals, and the
integrals against $X$ are those of \cref{rem:local-bdd}.
\end{lemma}

\begin{proof}
Localize and clip the integrands as necessary. Refine the level times of $Y$ of
mesh $2^{-m}$ by the deterministic grid of mesh $2^{-m}$, and truncate to finitely
many trades as in \cref{lem:cont-integral}. The telescoping identity
\[
  X_tY_t-X_0Y_0=\sum_iY_{t_i}(X_{t_{i+1}}-X_{t_i})+\sum_iX_{t_{i+1}}(Y_{t_{i+1}}-Y_{t_i}),
\]
with the last interval cut at $t$, holds pathwise. The first sum converges to
$\int Y\dd X$ by the proof of \cref{lem:cont-integral}. The second converges
locally uniformly to $\int X\dd Y$, with error on $[0,t]$ at most
$\omega_X(2^{-m};[0,t])\Var(Y;[0,t])\to0$ on every good prefix.

The square identity $(X_t-X_0)^2=2\int_0^t(X_s-X_0)\dd X_s+[X]_t$ follows by
telescoping along the Lebesgue partitions defining $[X]$: the integrand sums
converge by \cref{lem:cont-integral}, and the squared-increment sums converge
by~\ref{F:qv}. Combining it with the product identity for $X-X_0$ and $Y-Y_0$
and the pathwise square identity $(Y_t-Y_0)^2=2\int_0^t(Y_s-Y_0)\dd Y_s$ for the
continuous BV path $Y$ yields~\eqref{eq:square-BV} by linearity.
\end{proof}

\section{Canonical models and the initial \texorpdfstring{$\sigma$}{sigma}-field}
\label{sec:canonical}

\Cref{ass:P} is a completion condition on the filtration and fails on the raw
canonical space (see \cref{subsec:initial}). We construct a concrete model that
satisfies it, preserves a prescribed family of martingale laws, and separates the
completion issue from the convention at time zero. The laws certify the model and
give lower bounds on superhedging costs; $\E$ remains the superhedging
functional~\eqref{eq:outer}.

\subsection{Completion by a fixed polar ideal}

Let
\[
  \Omega=C_0([0,\infty),\R^d),\quad S_t(\omega)=\omega(t),\quad
  \F^0_t=\sigma(S_s:s\le t),\quad \F^0_\infty=\sigma(S_s:s\ge0).
\]
Fix a nonempty family $\Pp$ of probability measures on $(\Omega,\F^0_\infty)$
under which $S$ is a continuous local martingale for the raw filtration. One may
take all such measures; a concrete nondominated example is the family of laws of
$\sigma W$, $1\le\sigma\le2$, for a standard Brownian motion $W$. Define the
$\sigma$-ideal of $\Pp$-polar sets
\[
  \Nn^{\Pp}=\bigl\{D\subseteq\Omega:\ \text{for every }P\in\Pp\text{ there is }
  N_P\in\F^0_\infty\text{ with }D\subseteq N_P,\ P(N_P)=0\bigr\}.
\]
The null set $N_P$ may depend on $P$, and arbitrary subsets of polar sets belong
to $\Nn^\Pp$. Set
\begin{equation}\label{eq:G}
  \F=\F^0_\infty\vee\Nn^\Pp,\qquad \G_t=\bigcap_{u>t}\bigl(\F^0_u\vee\Nn^\Pp\bigr).
\end{equation}
This filtration is right-continuous, and every $P\in\Pp$ extends uniquely to
$\F$. It is a polar augmentation of the canonical filtration, in the spirit of the
robust filtrations of~\cite[Section~2.2]{STZ11}. All retained laws are treated
simultaneously; the singleton $\{\text{Wiener measure}\}$ is the simplest case.

\begin{proposition}[A noncircular model satisfying \cref{ass:P}]\label{prop:canonical}
For the filtration $\mathbb G=(\G_t)$, form $\Cc$ by the closure rules of
\cref{subsec:conventions}, with deterministic initial capitals. Every
$P\in\Pp$ makes the coordinate process a continuous $\mathbb G$-local martingale.
If $B\subseteq[0,\infty)\times\Omega$ is instantly blockable for this game, then
\begin{equation}\label{eq:projection}
  \pi_t(B):=\{\omega:\ \exists s\le t,\ (s,\omega)\in B\}\in\Nn^\Pp\subseteq\G_t .
\end{equation}
Thus \cref{ass:P} holds, including for arbitrary, not necessarily
measurable, subsets $B$. Moreover, let $Y\ge0$ be adapted, $\tau$ a bounded stopping time and
$P\in\Pp$, and suppose $Y_\tau$ is $P$-measurable (for instance, $Y$ optional).
Then
\begin{equation}\label{eq:lower-bound}
  \E Y\ge E_P\,Y_\tau .
\end{equation}
In particular $\E1=1$.
\end{proposition}

\begin{proof}
Fix $P\in\Pp$ and let $\mathbb F^P$ be the usual $P$-augmentation of the raw
filtration. Since $\Nn^\Pp$ consists of subsets of $P$-null sets,
$\G_t\subseteq\F^P_t$. The coordinate process is a local martingale in $\mathbb
F^P$, hence in $\mathbb G$: stopped at the raw hitting times of balls it is a
bounded continuous martingale, right limits of the filtration preserve its
martingale identities by backward martingale convergence, and completion by null
sets does not change them. The same hitting times localize in $\mathbb G$.

\emph{A supermartingale class containing $\Cc$.} Consider the class of extended
nonnegative $\mathbb F^P$-optional processes $Z$ such that
\begin{equation}\label{eq:strong-super}
  E_P\bigl[Z_\tau\mid\F^P_\sigma\bigr]\le Z_\sigma\quad
  \text{for all bounded stopping times }\sigma\le\tau,
\end{equation}
where conditional expectations may take the value $+\infty$. (This extended
version is needed because intermediate members of the closure defining $\Cc$ may
have infinite initial capital.) Nonnegative simple capital processes belong to
this class: their gains are continuous local martingales, and localization
followed by conditional Fatou gives~\eqref{eq:strong-super}. Optionality and
\eqref{eq:strong-super} are preserved by pointwise lower limits, again by
conditional Fatou. The class is also closed under adding a continuous local
martingale $L$ whenever $Z+L\ge0$: for bounded $\sigma\le\tau$, localize the
increments of $L$ after $\sigma$ and first restrict to $\F^P_\sigma$-events on which
$Z_\sigma$ and $L_\sigma$ are bounded; the stopped increments have conditional mean
zero, and conditional Fatou applied to the nonnegative stopped processes $Z+L$
gives~\eqref{eq:strong-super} where $Z_\sigma<\infty$, while it is automatic where
$Z_\sigma=\infty$. By minimality, this class contains $\Cc$.

\emph{Maximal inequality.} Let $Z\in\Cc$ with $Z_0=z<\infty$. Then $E_PZ_\tau\le z$ for
every bounded $\mathbb F^P$-stopping time $\tau$. For $a>0$ apply the optional
section theorem (\cite[Chapter~IV]{DM78}; see also \cite[Proposition~3.10]{NN11})
to the optional set $\{(s,\omega):s\le t,\ Z_s(\omega)>a\}$: for every $\eta>0$ there
is a stopping time $\rho\le t$ on $\{\rho<\infty\}$, with graph in this set, whose
probability $P(\rho<\infty)$ exceeds the measure of the projection minus $\eta$.
Since $Z_{\rho\wedge t}>a$ on $\{\rho<\infty\}$,
\[
  P\{\omega:\ \exists s\le t,\ Z_s(\omega)>a\}\le z/a .
\]
Consequently $\{\omega:\exists s\le t,\ Z_s(\omega)=\infty\}$ is $P$-null, and every
subset of it is contained in a member of $\F^0_\infty$ of $P$-measure zero.

\emph{Conclusion.} For an instantly blockable $B$, take its enforcing process
$Z\in\Cc$, $Z_0=1$. Its infinite-value projection up to time $t$ contains
$\pi_t(B)$. Since $P\in\Pp$ was arbitrary,~\eqref{eq:projection} follows. The
polar ideal was fixed \emph{before} $\Cc$ was constructed, so the argument does not
presuppose \cref{ass:P}. Finally,~\eqref{eq:lower-bound} follows by applying
$E_PS_\tau\le S_0$ to every finite-capital superhedge $S$ of $Y$.
\end{proof}

\begin{remark}
The completion can distinguish continuations inside polar sets, but every
retained martingale law is preserved. We assert neither equality of raw and
completed superhedging costs nor that every polar set is instantly blockable
(see \cref{subsec:nonlinear} for a counterexample to the latter). The family of
laws and the completion are fixed together before the trading class is defined.
\end{remark}

\subsection{Deterministic initial capitals and two exact alternatives}
\label{subsec:initial}

For $\mathbb G$, the convenient formulation replaces the literal condition
$\F_0=\{\emptyset,\Omega\}$ of~\cite{Lo23} by
\begin{center}
  \emph{$S_0$ is deterministic, and every simple capital process has deterministic
  initial capital.}
\end{center}
Here $S_0=0$. These conditions retain the scalar initial costs used throughout,
by \cref{rem:initial}; no argument above requires all $\G_0$-measurable variables
to be constant.

\paragraph{Why right-continuity at zero cannot simply be imposed.}
Let $d=1$ and define
\begin{equation}\label{eq:K-example}
  \theta_n=\inf\{t:\ S_t\le-n^{-2}\},\qquad K^n_t=n^{-1}+n\,S_{t\wedge\theta_n}.
\end{equation}
Each $K^n\ge0$ is a simple capital process, so $K=\liminf_nK^n\in\Cc$ and $K_0=0$.
Along the path $\omega_*(s)=s$ we have $\theta_n=\infty$ and $K_t(\omega_*)=\infty$ for
every $t>0$. Hence each singleton $\{(t,\omega_*)\}$, $t>0$, is instantly blockable,
with enforcer $1+K\in\Cc$. \Cref{ass:P} then forces $\{\omega_*\}\in\F_t$ for every
$t>0$. If the filtration is right-continuous at zero, $\{\omega_*\}\in\F_0$, so $\F_0$
is not trivial. On the full undelayed canonical space, \cref{ass:P},
right-continuity at zero and triviality of $\F_0$ are therefore incompatible. The
same example shows directly that the raw filtration violates \cref{ass:P}:
$\{\omega_*\}\notin\F^0_t$ for every finite $t$, because other paths share the prefix
of $\omega_*$ on $[0,t]$.

\paragraph{Two exact alternatives.}
\emph{(a) Trivial $\F_0$, right-continuity for $t>0$.} Keep the undelayed
coordinate process and set $\F_0=\{\emptyset,\Omega\}$, $\F_t=\G_t$ for $t>0$. At
time zero the relevant projections are empty; at positive times the proof of
\cref{prop:canonical} applies unchanged, since this filtration is contained in
$\mathbb G$. Right-continuity at zero is not needed for the results proved here.

\emph{(b) Full right-continuity and trivial $\F_0$.} Introduce a deterministic
delay,
\[
  \widetilde S_t(\omega)=\omega\bigl((t-1)^+\bigr),\qquad
  \widetilde\F_t=\begin{cases}\{\emptyset,\Omega\},&0\le t<1,\\ \G_{t-1},&t\ge1.\end{cases}
\]
This filtration is right-continuous, including at the joining time $1$, and
$\widetilde\F_0$ is trivial. All simple capital processes, and hence all members
of $\Cc$, are constant on $[0,1]$, so an enforcing process cannot become infinite
there. After time $1$ the preceding proof applies under each delayed law. This
model satisfies all three requirements without adding information at time zero.

\subsection{Nonlinearity already with one traded asset}\label{subsec:nonlinear}

Let $d=1$ and suppose $\Pp$ contains the laws $P_1,P_2$ of $W$ and $2W$. Fix $T>0$
and let $\Lambda\in\F^0_T$ be the event
\[
  \lim_{n\to\infty}\sum_{k=1}^{2^n}\bigl(S_{kT2^{-n}}-S_{(k-1)T2^{-n}}\bigr)^2=T .
\]
Under the law of $\sigma W$ the dyadic sums have mean $\sigma^2T$ and variance
$2\sigma^4T^22^{-n}$, so Chebyshev's inequality and Borel--Cantelli give
$P_1(\Lambda)=1$ and $P_2(\Lambda)=0$. Consider the time processes
$Y_t=\one_{\{t\ge T\}}\one_\Lambda$ and $Z_t=\one_{\{t\ge T\}}\one_{\Lambda^c}$. The
constant capital $1$ superhedges each of them, and~\eqref{eq:lower-bound} at time
$T$, under $P_1$ and $P_2$ respectively, gives
\[
  \E Y=\E Z=1,\qquad \E(Y+Z)=1 .
\]
Thus $\E$ is nondegenerate and genuinely nonlinear even with one basic asset.

\paragraph{Polar does not imply instantly blockable.}
Take $\Pp=\{\text{Wiener measure }W\}$ and $\Lambda_0=\{S_s=0\text{ for all }s\le T\}$,
so $W(\Lambda_0)=0$. Along the identically zero path every simple capital process
equals its initial capital, and both closure operations preserve this property.
Hence, for $Y^0_t=\one_{\{t\ge T\}}\one_{\Lambda_0}$, every superhedge has initial
capital at least $1$, and $\E Y^0=1$ although $W(\Lambda_0)=0$. In particular, a
Wiener law used for completion does not by itself prescribe the
quadratic-variation clock \wie; the two-asset example of \cref{subsec:clock}
imposes the clock through its traded securities.

\section{Upper Lenglart domination with an explicit gain}\label{sec:upper}

\begin{theorem}[Upper domination]\label{thm:upper}
Let $U,A$ be nonnegative adapted processes, continuous on initial intervals \wie,
with $U_0=A_0=0$. Suppose $A$ is increasing and there is $N\in\M$, $N_0=0$, with
\begin{equation}\label{eq:domination}
  U\le A+N\quad\text{\wie}
\end{equation}
Put $V=U^*$. Let $F:[0,\infty)\to[0,\infty)$ be continuous and increasing, with
$F(0)=0$, $F>0$ on $(0,\infty)$ and $F\in C^1((0,\infty))$, and assume that for some
$0<b<1$
\begin{equation}\label{eq:F-growth}
  xF'(x)\le bF(x)\qquad(x>0).
\end{equation}
Then
\begin{equation}\label{eq:upper}
  \E F(V)\le\frac{b^{-b}}{1-b}\,\E F(A).
\end{equation}
More precisely, for every $\varepsilon>0$ the explicit martingale $J^\varepsilon\in\M$,
$J^\varepsilon_0=0$, defined in~\eqref{eq:J} satisfies
\begin{equation}\label{eq:upper-pathwise}
  F(V)\le\frac{b^{-b}}{1-b}\,F(A)+J^\varepsilon+F(\varepsilon)\quad\text{\wie}
\end{equation}
Concavity of $F$ is not required.
\end{theorem}

\begin{proof}
\emph{Step 1: a level-wise inequality.} Fix $c>0$ and define the continuous
increasing clock and its hitting times
\[
  \Theta=V\vee(A/c),\qquad \tau_\lambda=\inf\{t:\ \Theta_t\ge\lambda\}\quad(\lambda>0).
\]
Each $\tau_\lambda$ is a stopping time by the hitting-time lemma. We claim that, on
every good initial interval,
\begin{equation}\label{eq:level}
  \one_{\{V_t\ge\lambda\}}\le\one_{\{A_t\ge c\lambda\}}+\frac{A_t\wedge c\lambda}{\lambda}
  +\frac{N_{t\wedge\tau_\lambda}}{\lambda}.
\end{equation}
First we show the inequality with the last two terms replaced by
$U_{t\wedge\tau_\lambda}/\lambda$. If $V_t\ge\lambda$ and $A_t<c\lambda$, then
$\tau_\lambda\le t$ and, by continuity, $\Theta_{\tau_\lambda}=\lambda$ while
$A_{\tau_\lambda}/c<\lambda$; hence $V_{\tau_\lambda}=\lambda$, and since $V$ is the
running maximum of $U$, also $U_{\tau_\lambda}=\lambda$. In every other case the
inequality follows from $U\ge0$. Now~\eqref{eq:domination} and
$A_{t\wedge\tau_\lambda}\le A_t\wedge c\lambda$ give~\eqref{eq:level}.

\emph{Step 2: consequences of the growth condition.} Integrating~\eqref{eq:F-growth}
gives
\begin{equation}\label{eq:F-scaling}
  F(rx)\le r^bF(x)\qquad(r\ge1,\ x>0).
\end{equation}
For $\lambda\ge x$, $F'(\lambda)\le bF(\lambda)/\lambda\le bF(x)x^{-b}\lambda^{b-1}$, and
therefore
\begin{equation}\label{eq:tail}
  \int_x^\infty\frac{F'(\lambda)}{\lambda}\dd\lambda\le\frac{b}{1-b}\,\frac{F(x)}{x}.
\end{equation}

\emph{Step 3: the gain.} For $\varepsilon>0$ define
\begin{equation}\label{eq:J}
  g_\varepsilon(z)=\int_{\varepsilon\vee z}^\infty\frac{F'(\lambda)}{\lambda}\dd\lambda,
  \qquad J^\varepsilon=\int g_\varepsilon(\Theta)\dd N .
\end{equation}
By~\eqref{eq:tail} the integrand is bounded by $g_\varepsilon(0)<\infty$; it is continuous
and nonincreasing, so $J^\varepsilon\in\M$ by \cref{lem:bv-integrand}. We claim the
deterministic identity
\begin{equation}\label{eq:J-mixture}
  J^\varepsilon_t=\int_\varepsilon^\infty\frac{F'(\lambda)}{\lambda}\,N_{t\wedge\tau_\lambda}\dd\lambda .
\end{equation}
By~\eqref{eq:bv-integral},
\[
  J^\varepsilon_t=g_\varepsilon(\Theta_t)N_t+\int_{\{s\le t:\ \Theta_s>\varepsilon\}}
  N_s\,\frac{F'(\Theta_s)}{\Theta_s}\dd\Theta_s .
\]
In the Stieltjes integral, the continuous increasing clock $\Theta$ maps its
Stieltjes measure onto Lebesgue measure on its range, with
$N_{\tau_\lambda}$ the value of $N$ at level $\lambda$ (plateau levels form a countable
set and do not matter). This gives the part of~\eqref{eq:J-mixture} from $\varepsilon$
to $\Theta_t$ when $\Theta_t>\varepsilon$. For $\lambda>\Theta_t$ we have $\tau_\lambda>t$, so
$N_{t\wedge\tau_\lambda}=N_t$, and the first term supplies the remaining tail.

\emph{Step 4: integration over levels.} Integrate~\eqref{eq:level} against
$F'(\lambda)\dd\lambda$ over $[\varepsilon,\infty)$, pathwise. The left side is at least
$F(V_t)-F(\varepsilon)$. On the right we may extend the two nonnegative terms down to
$\lambda=0$. With $a=A_t>0$,
\begin{align*}
  \int_0^\infty F'(\lambda)\one_{\{a\ge c\lambda\}}\dd\lambda&=F(a/c),\\
  \int_0^\infty\frac{F'(\lambda)}{\lambda}(a\wedge c\lambda)\dd\lambda
  &=cF(a/c)+a\int_{a/c}^\infty\frac{F'(\lambda)}{\lambda}\dd\lambda\le\frac{c}{1-b}F(a/c),
\end{align*}
the last step by~\eqref{eq:tail}; for $a=0$ both integrals vanish. Together
with~\eqref{eq:J-mixture},
\[
  F(V)\le\Bigl(1+\frac{c}{1-b}\Bigr)F(A/c)+J^\varepsilon+F(\varepsilon)\quad\text{\wie}
\]
Choose $c=b$, so that $1+c/(1-b)=1/(1-b)$, and apply~\eqref{eq:F-scaling} with
$r=1/b$; this is~\eqref{eq:upper-pathwise}. \Cref{lem:transfer} and
$\varepsilon\downarrow0$ give~\eqref{eq:upper}, since $F(\varepsilon)\to0$.
\end{proof}

\begin{remark}[Choice of $c$; what is being integrated]\label{rem:upper}
\begin{enumerate}[label=(\alph*)]
\item For $0<c\le1$,~\eqref{eq:F-scaling} bounds the prefactor
  $(1+\frac{c}{1-b})F(A/c)$ by $\phi(c)F(A)$ with
  $\phi(c)=\frac{1-b+c}{1-b}\,c^{-b}$. The function $\phi$ is minimized at $c=b$,
  where $\phi(b)=b^{-b}/(1-b)$; for $F(x)=x^b$ this is the constant of the monotone
  Lenglart inequality, cf.~\cite{GS21}.
\item Identity~\eqref{eq:J-mixture} \emph{represents} an already constructed
  bounded-integrand gain as a mixture over levels. It is not a claim that
  arbitrary uncountable mixtures of martingales belong to $\M$. No stochastic
  Fubini theorem and no interchange of $\E$ with a level integral is used.
\end{enumerate}
\end{remark}

\section{Reverse comparison and low exponents}\label{sec:reverse}

\begin{theorem}[Concave comparison under an exact compensator]\label{thm:reverse}
Keep the assumptions of \cref{thm:upper}, strengthen~\eqref{eq:domination} to
\begin{equation}\label{eq:exact}
  U=A+N\ge0,
\end{equation}
and suppose that $F$ is concave and
\begin{equation}\label{eq:F-index}
  0<a\le\frac{xF'(x)}{F(x)}\le b<1\qquad(x>0).
\end{equation}
Then
\begin{equation}\label{eq:two-sided}
  a^{b}\,\E F(A)\le\E F(V)\le\frac{b^{-b}}{1-b}\,\E F(A).
\end{equation}
More precisely, for every $\varepsilon>0$ the explicit martingale $K^\varepsilon\in\M$,
$K^\varepsilon_0=0$, defined below satisfies
\begin{equation}\label{eq:reverse-pathwise}
  F(A)\le a^{-b}F(V)+a^{-b}F(\varepsilon)-K^\varepsilon\quad\text{\wie}
\end{equation}
\end{theorem}

\begin{proof}
Only the lower bound is new. Put $k=1/a$ and
\[
  w^\varepsilon=F'\bigl(k(V+\varepsilon)\bigr),\qquad K^\varepsilon=\int w^\varepsilon\dd N .
\]
By concavity, $w^\varepsilon$ is bounded by $F'(k\varepsilon)$, continuous and
nonincreasing, so $K^\varepsilon\in\M$ by \cref{lem:bv-integrand}. Define
$\int_0^tw^\varepsilon\dd U:=\int_0^tw^\varepsilon\dd A+K^\varepsilon_t$; by~\eqref{eq:bv-integral}
and~\eqref{eq:exact} this equals $w^\varepsilon_tU_t-\int_0^tU_s\dd w^\varepsilon_s$.

On the open set $\{U<V\}$ the running maximum $V$ is locally constant, so the
measure $\dd w^\varepsilon$ is carried by $\{U=V\}$ and $\int U\dd w^\varepsilon=\int V\dd w^\varepsilon$.
Integration by parts for the continuous BV path $V$ and the chain rule (which
uses only $F\in C^1$) give
\begin{equation}\label{eq:wdU}
  \int_0^tw^\varepsilon\dd U=\int_0^tw^\varepsilon\dd V-w^\varepsilon_t(V_t-U_t)
  =\frac{F(k(V_t+\varepsilon))-F(k\varepsilon)}{k}-w^\varepsilon_t(V_t-U_t).
\end{equation}
Since $A$ is increasing with $A_0=0$ and $w^\varepsilon$ is nonincreasing,
\begin{equation}\label{eq:wA}
  w^\varepsilon_tA_t\le\int_0^tw^\varepsilon\dd A
  \le aF\bigl(k(V_t+\varepsilon)\bigr)-aF(k\varepsilon)-K^\varepsilon_t .
\end{equation}
Set $z=k(V_t+\varepsilon)$. The tangent inequality for concave $F$ and~\eqref{eq:wA}
yield
\[
  F(A_t)\le F(z)+F'(z)(A_t-z)\le F(z)-zF'(z)+aF(z)-aF(k\varepsilon)-K^\varepsilon_t .
\]
By the lower bound in~\eqref{eq:F-index}, $zF'(z)\ge aF(z)$, so the middle terms
are nonpositive. Dropping them and the term $-aF(k\varepsilon)\le0$,
and using~\eqref{eq:F-scaling} with $r=k$,
\[
  F(A_t)\le F(z)-K^\varepsilon_t\le a^{-b}F(V_t+\varepsilon)-K^\varepsilon_t .
\]
Concavity and $F(0)=0$ give subadditivity, $F(x+\varepsilon)\le F(x)+F(\varepsilon)$,
which proves~\eqref{eq:reverse-pathwise}. Apply \cref{lem:transfer} and let
$\varepsilon\downarrow0$.
\end{proof}

\begin{corollary}[Power comparisons]\label{cor:powers}
Under~\eqref{eq:exact}, for $0<r<1$,
\begin{equation}\label{eq:powers}
  r^{r}\,\E A^{r}\le\E V^{r}\le\frac{r^{-r}}{1-r}\,\E A^{r}.
\end{equation}
The upper inequality remains valid under the domination~\eqref{eq:domination}.
\end{corollary}

\begin{proof}
Take $F(x)=x^r$ and $a=b=r$.
\end{proof}

\begin{remark}[The identity cannot be weakened]\label{rem:reverse-false}
The lower bound fails under domination alone: take $U\equiv0$, $A_t=t$, $N\equiv0$,
stopped at time one. The proofs use the regularized gains $J^\varepsilon,K^\varepsilon$; they
neither need nor assert convergence of their (possibly singular) integrands as
$\varepsilon\downarrow0$.
\end{remark}

\begin{example}\label{ex:mixtures}
For $F(x)=x^{r_1}+x^{r_2}$ with $0<r_1\le r_2<1$, the ratio $xF'(x)/F(x)$ is a
weighted average of $r_1$ and $r_2$, so \cref{thm:reverse} applies with $a=r_1$,
$b=r_2$. More generally, positive finite mixtures of powers with exponents in a
compact subinterval of $(0,1)$ are admissible.
\end{example}

\section{Dimension-free Hilbert-valued inequalities}\label{sec:hilbert}

\begin{definition}\label{def:hilbert-mart}
Let $\Hs$ be a separable real Hilbert space. An \emph{$\Hs$-valued model-free
martingale} is an adapted $\Hs$-valued process $M$, strongly continuous on every
initial interval \wie, such that for one fixed orthonormal basis $(e_j)$ every
coordinate $M^j=\ip{M}{e_j}$ belongs to $\M$. We assume $M_0=0$; a deterministic
initial value may be subtracted.
\end{definition}

Strong continuity is part of the hypothesis; we do not infer a strongly
continuous version from coordinatewise continuity (\cref{subsec:construct} gives a
sufficient condition). For fixed $h\in\Hs$, $\ip{M}{h}\in\M$: if $P_n$ is the
projection onto the first $n$ coordinates and $M^*_t=\sup_{s\le t}\norm{M_s}$, then
$\sup_{s\le t}|\ip{M_s}{h-P_nh}|\le M^*_t\norm{h-P_nh}\to0$.

\begin{proposition}[Trace quadratic variation]\label{prop:trace}
The process $Q=\sum_{j\ge1}[M^j]$ is finite, continuous and increasing on initial
intervals \wie For any two fixed orthonormal bases the resulting traces agree
\wie, and
\begin{equation}\label{eq:trace-mart}
  \norm{M}^2-Q\in\M .
\end{equation}
\end{proposition}

\begin{proof}
Put $Q_n=\sum_{j\le n}[M^j]$ and $\sigma_K=\inf\{t:\norm{M_t}\ge K\}$, a stopping time
because $\norm M$ is adapted and continuous \wie By~\ref{F:qv},
$\norm{P_nM}^2-Q_n\in\M$, so~\ref{F:equal} gives
\[
  \E Q_n^{\sigma_K}=\E\norm{P_nM^{\sigma_K}}^2\le K^2 .
\]
Fatou's lemma gives $\E Q^{\sigma_K}\le K^2$, so the property that this stopped trace
is infinite is instantly blockable. Taking countably many integers $K$ and using
that $M$ is bounded on good compact intervals proves local finiteness of $Q$.

Each tail $Q-Q_n$ is increasing, so $\sup_{s\le t}|Q_s-Q_n(s)|=Q_t-Q_n(t)\to0$, and
$Q$ is continuous. Since a continuous $\Hs$-valued path has compact range, $P_nM\to
M$ uniformly on compact intervals. Hence $\norm{P_nM}^2-Q_n\to\norm M^2-Q$ locally
uniformly \wie, proving~\eqref{eq:trace-mart}.

For another fixed basis, the same construction gives $Q'$ with
$\norm M^2-Q'\in\M$. Then $Q-Q'$ is a continuous finite-variation martingale
starting from zero, and \cref{lem:fv} shows $Q=Q'$ \wie
\end{proof}

\begin{theorem}[Hilbert-valued BDG]\label{thm:hilbert}
For every $p>0$ there are constants $c_p,C_p>0$, independent of $\Hs$, such that
\begin{equation}\label{eq:hilbert-BDG}
  c_p\,\E Q^{p/2}\le\E(M^*)^p\le C_p\,\E Q^{p/2}.
\end{equation}
One may take
\begin{equation}\label{eq:hilbert-constants}
  c_p=(p/2)^{p/2},\quad C_p=\frac{(p/2)^{-p/2}}{1-p/2}\quad(0<p<2);\qquad
  c_p=D_{p/2}^{-1},\quad C_p=D_{p/2}\quad(p\ge2),
\end{equation}
where, for $q\ge1$, with $B_q$ as in~\eqref{eq:Bp},
\begin{equation}\label{eq:Dq}
  D_q=\Bigl(\frac{\delta_q+\sqrt{\delta_q^2+4\gamma_q}}{2}\Bigr)^2,\qquad
  \gamma_q=2^{q-1},\quad\delta_q=2^{2q-1}B_q .
\end{equation}
Moreover, for every $F$ as in \cref{thm:reverse},
\begin{equation}\label{eq:hilbert-F}
  a^{b}\,\E F(Q)\le\E F\bigl((M^*)^2\bigr)\le\frac{b^{-b}}{1-b}\,\E F(Q).
\end{equation}
\end{theorem}

\begin{proof}
\emph{Low exponents and~\eqref{eq:hilbert-F}.} Apply \cref{thm:reverse} to
$U=\norm M^2$, $A=Q$, $N=\norm M^2-Q$; \cref{prop:trace} verifies the hypotheses,
and $V=U^*=(M^*)^2$. For $0<p<2$ take $F(x)=x^{p/2}$.

\emph{Exponents $p\ge2$, finite dimension.} Let $\Hs=\R^d$, $R=M^*$ and
$L=(\norm M^2-Q)/2\in\M$. We claim
\begin{equation}\label{eq:LRQ}
  [L]_t\le R_t^2\,Q_t .
\end{equation}
Use common proper summably fine partitions for $M^1,\dots,M^d,L$. On each
partition interval,
$\Delta L=\ip{\tfrac12(M_{\mathrm{new}}+M_{\mathrm{old}})}{\Delta M}-\tfrac12\Delta Q$, so for
$\eta>0$
\[
  \sum(\Delta L)^2\le(1+\eta)R_t^2\sum\norm{\Delta M}^2+\tfrac14(1+\eta^{-1})\sum(\Delta Q)^2 .
\]
Since $Q=\norm M^2-2L$, its oscillations on these partitions tend to zero, and as
$Q$ is increasing, $\sum(\Delta Q)^2\le\max|\Delta Q|\,Q_t\to0$. Passing to the limit and
letting $\eta\downarrow0$ gives~\eqref{eq:LRQ}.

Set $q=p/2\ge1$ and first stop at $\rho_K=\inf\{t:R_t\ge K\text{ or }Q_t\ge K\}$, so
that all moments below are finite. With stopped processes understood, let
$u=\E R^{p}$ and $v=\E Q^{q}$. From $R^2\le Q+2L^*$, $Q\le R^2+2L^*$,
$(x+y)^q\le2^{q-1}(x^q+y^q)$, \ref{F:BDG} and~\eqref{eq:LRQ},
\[
  \E(L^*)^q\le B_q\,\E[L]^{q/2}\le B_q\,\E\bigl(R^{q}Q^{q/2}\bigr)\le B_q\sqrt{uv},
\]
where the outer Cauchy--Schwarz inequality is legitimate: apply sublinearity
to $\xi\zeta\le\xi^2/(2r)+r\zeta^2/2$ and optimize over deterministic $r>0$.
Hence
\begin{equation}\label{eq:uv}
  u\le\gamma_qv+\delta_q\sqrt{uv},\qquad v\le\gamma_qu+\delta_q\sqrt{uv}.
\end{equation}
If $v>0$, the first inequality is a quadratic inequality for $\sqrt{u/v}$ and gives
$u\le D_qv$; symmetrically $v\le D_qu$. Zero values follow directly
from~\eqref{eq:uv}. Letting $K\to\infty$ and using \cref{lem:summable}(a) gives
the result with constants independent of $d$.

\emph{General $\Hs$.} We have $(P_nM)^*_t\uparrow M^*_t$ and $Q_n\uparrow Q$; apply the
finite-dimensional result and monotone convergence once more.
\end{proof}

\begin{remark}[Constants and continuity]\label{rem:hilbert-constants}
\begin{enumerate}[label=(\alph*)]
\item At $p=1$ the theorem gives
  $\tfrac1{\sqrt2}\,\E\sqrt Q\le\E M^*\le2\sqrt2\,\E\sqrt Q$. The constants for
  $p\ge2$ are coarse, and the divergence of the low-exponent upper constant as
  $p\uparrow2$ is an artefact of the proof, not a claim about optimal constants.
\item Continuity is essential below $p=1$. The upper discrete BDG inequality fails
  for $0<p<1$: let the $n$ independent centered increments of a random walk equal
  $-1$ with probability $1-\varepsilon$ and $(1-\varepsilon)/\varepsilon$ with probability $\varepsilon$.
  For fixed $n$, as $\varepsilon\downarrow0$, the event that all increments equal $-1$ has
  probability tending to one, while the complementary event contributes at most
  of order $n\varepsilon\cdot(n/\varepsilon)^p\to0$. Hence the $p$-th moment of the maximum
  tends to $n^p$ and the $p/2$-th moment of the discrete square function tends to
  $n^{p/2}$; their ratio is unbounded in $n$.
\end{enumerate}
\end{remark}

\begin{corollary}[Stopped and event-localized comparisons]\label{cor:localized}
Let $\tau\le\sigma$ be stopping times and $\zeta$ a bounded real $\F_\tau$-measurable
variable. Then $Y_t=\zeta(M_{t\wedge\sigma}-M_{t\wedge\tau})$ is an $\Hs$-valued martingale
with trace $Q^Y_t=\zeta^2(Q_{t\wedge\sigma}-Q_{t\wedge\tau})$, and \cref{thm:hilbert} applies
to the pair $(Y,Q^Y)$. Taking $\zeta=\one_E$, $E\in\F_\tau$, gives an event-localized
inequality without defining a conditional outer expectation.
\end{corollary}

\begin{proof}
Use simple integration coordinatewise and~\ref{F:simple}, then sum the brackets.
\end{proof}

\subsection{Constructing strongly continuous Hilbert-valued martingales}
\label{subsec:construct}

Strong continuity can be verified before the $\ell^2$-valued process is
constructed. The following sufficient condition uses only scalar BDG, and all
outer expectations remain expectations of time processes.

\begin{proposition}[Summable-coordinate construction]\label{prop:construct}
Let $X^j\in\M$, $X^j_0=0$, $j\ge1$, and suppose that for every integer $T\ge1$
\begin{equation}\label{eq:summable}
  \sum_{j=1}^\infty\E\bigl([X^j]^T\bigr)<\infty .
\end{equation}
Then there is a finite adapted $\ell^2$-valued process $M$, strongly continuous on
initial intervals \wie, with $\ip{M}{e_j}=X^j$ on whole initial intervals \wie,
simultaneously for all $j$. Its trace is $Q=\sum_j[X^j]$ and $\norm M^2-Q\in\M$.
If $P_n$ is the projection onto the first $n$ coordinates ($P_0=0$), then for
every integer $T\ge1$ and $n\ge0$,
\begin{equation}\label{eq:tail-estimate}
  \E\Bigl[\Bigl(\sup_{s\le\cdot\wedge T}\norm{(I-P_n)M_s}_{\ell^2}\Bigr)^2\Bigr]
  \le36\sum_{j>n}\E\bigl([X^j]^T\bigr).
\end{equation}
\end{proposition}

\begin{proof}
For fixed $j,T$ consider the adapted, nonnegative, nondecreasing process
\[
  V^{j,T}_t=\sup\bigl\{|X^j_{q\wedge T}|^2:\ q\in(\Q\cap[0,t])\cup\{t\}\bigr\}.
\]
On every prefix on which
$X^j$ is continuous and finite it equals $\sup_{s\le t\wedge T}|X^j_s|^2$, so~\ref{F:BDG}
with $B_2=36$ gives $\E V^{j,T}\le36\,\E([X^j]^T)$. By countable subadditivity
$V^T=\sum_jV^{j,T}$ has finite outer expectation, so by \cref{lem:summable}(b) it
is finite on initial intervals \wie

Intersect these properties over integers $T$ with the continuity properties of all
coordinates. On the resulting instantly enforceable set of prefixes, for any
integer $T\ge t$,
\[
  \sup_{s\le t}\sum_{j>n}|X^j_s|^2\le\sum_{j>n}V^{j,T}_t\xrightarrow[n\to\infty]{}0,
\]
so the finite-coordinate vectors converge uniformly in $\ell^2$ there, and the
limit is strongly continuous.

For a globally defined version, replace any nonfinite coordinate value by zero, and
at each time take the $\ell^2$-limit of the finite vectors when it exists and zero
otherwise. The Cauchy criterion is a countable measurable condition, so this gives a
finite adapted $\ell^2$-valued process whose coordinates equal $X^j$ on all good
prefixes; each coordinate belongs to $\M$ by closure under locally uniform
convergence \wie \Cref{prop:trace} identifies the trace and the square
martingale. On good prefixes the squared tail maximum is bounded by
$\sum_{j>n}V^{j,T}$, and~\eqref{eq:tail-estimate} follows from~\ref{F:BDG} and
countable subadditivity.
\end{proof}

\begin{remark}\label{rem:construct}
If $Y^j$ are zero-start scalar martingales with
$\sup_j\E([Y^j]^T)\le K_T<\infty$ for each integer $T$ and $(a_j)\in\ell^2$ is
deterministic, then $X^j=a_jY^j$ satisfies~\eqref{eq:summable}. All coordinates and
certificates live in the same fixed market; forming the series introduces no new
basic assets. A deterministic initial vector may be added provided it lies in
$\ell^2$; bracket summability alone gives no control of initial coordinates, as
the constant family $X^j\equiv1$ shows.
\end{remark}

\section{Quantitative truncated variation}\label{sec:tv}

For a continuous real path $x$ and $c>0$ define the truncated variation
\[
  \TV^c(x,[0,t])=\sup_{n\ge1}\ \sup_{0\le t_0<\dots<t_n\le t}\ \sum_{i=1}^n
  \bigl(|x(t_i)-x(t_{i-1})|-c\bigr)_+ .
\]
Let $y^c$ be the causal play output with radius $c/2$ and initial value
$y^c(0)=x(0)$. Thus $z^c=x-y^c\in[-c/2,c/2]$, and the positive and negative
variation measures of $y^c$ are carried by $\{z^c=c/2\}$ and $\{z^c=-c/2\}$
respectively.

\begin{lemma}[Cost of the centred initial value]\label{lem:play}
For every continuous $x$, $c>0$ and $t\ge0$,
\[
  0\le\Var(y^c,[0,t])-\TV^c(x,[0,t])\le c/2 .
\]
\end{lemma}

\begin{proof}
We use the variational characterization of~\cite{LG15} (Theorem~8,
Corollary~13 and Remark~15 of the arXiv version, in the constant-boundary case):
the infimum of $\Var(g,[0,t])$ over regulated $g$ with $\norm{g-x}_\infty\le c/2$
equals $\TV^c(x,[0,t])$, and among such $g$ with prescribed initial value the play
output minimizes the variation. The lower bound follows since
$\norm{x-y^c}_\infty\le c/2$. For the upper bound, take an (approximate) unrestricted
minimizer $g$ and change its value at time zero to $x(0)$. This is an admissible
competitor for the prescribed-initial-value problem whose variation is larger by
at most $|g(0)-x(0)|\le c/2$; minimality of the play output concludes the proof.
\end{proof}

\begin{theorem}[Martingale error and a bounded remainder]\label{thm:tv}
Let $X\in\M$, $Q=[X]$, and for $c>0$ put $T^c_t=c\,\TV^c(X,[0,t])$. There exist
$M^c\in\M$, $M^c_0=0$, and a process $R^c$ such that, \wie,
\begin{equation}\label{eq:tv-decomp}
  T^c=Q+M^c-R^c,\qquad 0\le R^c\le\tfrac34c^2,\qquad [M^c]\le c^2Q .
\end{equation}
Consequently, for every $p>0$,
\begin{equation}\label{eq:tv-moment}
  \E\bigl[((T^c-Q)^*)^p\bigr]\le\kappa_p\Bigl(C_p\,c^p\,\E\bigl[Q^{p/2}\bigr]
  +\bigl(\tfrac34c^2\bigr)^p\Bigr),\qquad\kappa_p=\max\{1,2^{p-1}\},
\end{equation}
where $C_p$ is the scalar case of~\eqref{eq:hilbert-constants} (or $C_p=B_p$
from~\eqref{eq:Bp} when $p\ge1$), and
\begin{equation}\label{eq:tv-cost}
  \E T^c\le\E Q\le\E T^c+\tfrac34c^2 .
\end{equation}
The same statements hold after stopping.
\end{theorem}

\begin{proof}
Apply the causal play construction prefixwise to $X$ and write $Z^c=X-Y^c$. The
play map is nonanticipating, so its outputs are adapted; on every good prefix they
are continuous and $Y^c$ has locally bounded variation. The support conditions of
the reflection give
\[
  2\int_0^tZ^c_s\dd Y^c_s=c\,\Var(Y^c,[0,t]).
\]
Since $Z^c_0=0$, \cref{lem:product} yields
$c\Var(Y^c,[0,t])=Q_t+M^c_t-(Z^c_t)^2$ with $M^c=2Z^c\cdot X$. Put
\[
  R^c_t=(Z^c_t)^2+c\bigl(\Var(Y^c,[0,t])-\TV^c(X,[0,t])\bigr).
\]
Then $T^c=Q+M^c-R^c$, and \cref{lem:play} gives
$0\le R^c\le c^2/4+c\cdot c/2=3c^2/4$. By \cref{lem:cont-integral},
$[M^c]_t=4\int_0^t(Z^c_s)^2\dd Q_s\le c^2Q_t$.

The moment estimate follows from $(T^c-Q)^*\le(M^c)^*+\frac34c^2$, the scalar BDG
inequality, subadditivity, and $(x+y)^p\le\kappa_p(x^p+y^p)$.

For~\eqref{eq:tv-cost} no linearity of $\E$ is used. If $U\in\Cc$ dominates $Q$, then
$U+M^c\ge T^c+R^c\ge T^c\ge0$, and~\ref{F:transfer} shows that $T^c$ is superhedged
at cost $U_0$. Conversely, if $U\in\Cc$ dominates $T^c$, then
$U+\frac34c^2-M^c\ge Q\ge0$, so $Q$ is superhedged at cost $U_0+\frac34c^2$. Instantly
blockable exceptions are covered by a hedge of arbitrarily small initial capital
before taking infima.
\end{proof}

\begin{corollary}[A simultaneous all-scale rate]\label{cor:rate}
On one instantly enforceable set of pairs $(t,\omega)$, for every $0<\alpha<1$,
\[
  \sup_{0\le s\le t}\bigl|c\,\TV^c(X,[0,s])-[X]_s\bigr|=o(c^\alpha)\qquad(c\downarrow0).
\]
\end{corollary}

\begin{proof}
Fix an integer $v\ge1$, let $\rho_v=\inf\{t:Q_t\ge v\}$, and write
$D_n=((T^{1/n}-Q)_{\cdot\wedge\rho_v})^*$. For rational $\alpha\in(0,1)$ choose an integer
$p$ with $p(1-\alpha)>1$. By~\eqref{eq:tv-moment},
\[
  \sum_{n\ge1}\E\bigl[(n^\alpha D_n)^p\bigr]
  \le\kappa_p\sum_{n\ge1}\Bigl(C_pv^{p/2}n^{-p(1-\alpha)}+(3/4)^pn^{-p(2-\alpha)}\Bigr)<\infty,
\]
and \cref{lem:summable}(b) gives $n^\alpha D_n\to0$ \wie

To pass to all $c$, let $1/(n+1)\le c\le1/n$. Since $c\mapsto\TV^c(x,[0,s])$ is
nonincreasing,
\[
  \frac{n}{n+1}T^{1/n}_s\le T^c_s\le\frac{n+1}{n}T^{1/(n+1)}_s,
\]
and therefore, on the stopped interval,
\[
  \bigl((T^c-Q)_{\cdot\wedge\rho_v}\bigr)^*\le(1+1/n)\max(D_n,D_{n+1})+v/n .
\]
Both terms are $o(c^\alpha)$, the last because $\alpha<1$. Intersect the resulting
instantly enforceable sets over integers $v$ and rational $\alpha\in(0,1)$; an
arbitrary $\alpha<1$ is handled by a larger rational exponent below one. Finally,
every good compact prefix has finite $Q_t$, so any integer $v>Q_t$ removes the
localization there.
\end{proof}

\section{Continuous adaptive tolerances}\label{sec:adaptive}

\begin{theorem}[Weighted play variation]\label{thm:adaptive}
Let $X\in\M$, $Q=[X]$, and let $\varepsilon$ be an adapted, strictly positive process
with continuous trajectories on initial intervals \wie On each good prefix let
$Y^\varepsilon$ be the causal play output initialized at $X_0$ with
$Z^\varepsilon=X-Y^\varepsilon\in[-\varepsilon/2,\varepsilon/2]$, and define
\[
  A^\varepsilon_t=\int_0^t\varepsilon_s\dd\Var(Y^\varepsilon,[0,s]).
\]
Then, \wie,
\[
  A^\varepsilon=Q+M^\varepsilon-(Z^\varepsilon)^2,\qquad M^\varepsilon=2Z^\varepsilon\cdot X\in\M,\qquad
  [M^\varepsilon]_t=4\int_0^t(Z^\varepsilon_s)^2\dd Q_s\le\int_0^t\varepsilon_s^2\dd Q_s .
\]
In particular, if $0<\varepsilon\le\delta$ everywhere for a constant $\delta$, then for every
$p>0$
\[
  \E\bigl[((A^\varepsilon-Q)^*)^p\bigr]\le\kappa_p\Bigl(C_p\,\delta^p\,\E\bigl[Q^{p/2}\bigr]
  +(\delta^2/4)^p\Bigr),
  \qquad
  \E A^\varepsilon\le\E Q\le\E A^\varepsilon+\delta^2/4 .
\]
\end{theorem}

\begin{proof}
On a deterministic compact interval the positive continuous function $\varepsilon$ has a
positive minimum. Apply the Skorokhod map in the time-dependent interval
$[-\varepsilon/2,\varepsilon/2]$ to the input $X-X_0$; by~\cite[Theorem~2.6 and
Corollary~2.4]{BKR09} there is a unique continuous residual and a locally BV
regulator with the usual support conditions. The map is causal and continuous in
the input on compacts, so the outputs are adapted; localizing the interval and using
uniqueness gives consistent outputs on all finite prefixes. No bounded-variation
assumption on $\varepsilon$ is needed.

Where $Y^\varepsilon$ increases the residual equals $\varepsilon/2$, and where it decreases the
residual equals $-\varepsilon/2$. Hence $2\int_0^tZ^\varepsilon_s\dd Y^\varepsilon_s=A^\varepsilon_t$.
\Cref{lem:product} gives the identity, and \cref{lem:cont-integral} with
\cref{rem:local-bdd} gives the bracket formula. The quantitative and signed cost
estimates are proved as in \cref{thm:tv}, with the remainder
$0\le(Z^\varepsilon)^2\le\delta^2/4$.
\end{proof}

\begin{remark}[Countable families and the positive-gap condition]\label{rem:adaptive}
For a prescribed countable family of tolerances $0<\varepsilon_n\le\delta_n$ with
$\sum_n\delta_n^p<\infty$ for some $p>0$, the moment estimate after bracket
localization, countable subadditivity and \cref{lem:summable}(b) show that
$A^{\varepsilon_n}\to Q$ locally uniformly \wie This does not give a common
exceptional set for uncountable families of arbitrary adapted tolerances. Strict
positivity on each finite prefix is essential for the locally BV regulator;
allowing the two boundaries to touch requires additional hypotheses.
\end{remark}

\section{Concrete infinite-dimensional examples}\label{sec:examples}

\subsection{One basic asset and deterministic integrands}\label{subsec:one-asset}

Let $S$ be a continuous basic price with $S_0=0$ in a market satisfying the
framework assumptions; for instance $S_t(\omega)=\omega(t)$ on $C_0([0,\infty),\R)$ with
a completed filtration as in \cref{sec:canonical}. Index the standard basis of
$\ell^2$ by $j\ge0$, put $u=t\wedge1$, and define
\begin{equation}\label{eq:Ij}
  M^j_t=2^{-(j+1)}I_j(t),\qquad I_0(t)=S_u,\qquad
  I_j(t)=u^jS_u-j\int_0^us^{j-1}S_s\dd s\quad(j\ge1).
\end{equation}
These are pathwise Lebesgue integrals of continuous functions; in
stochastic-integral notation, $I_j(t)=\int_0^{t\wedge1}s^j\dd S_s$. No integration
theorem is needed: approximate $s^j$ on $[0,1]$ by its left-step values on dyadic
partitions and hold zero after time~$1$. Each resulting gain is a bounded-integrand,
finite-trade capital process; discrete integration by parts and continuity of $S$
give uniform convergence to~\eqref{eq:Ij}, so $I_j\in\M$. The corresponding
simple-integrand brackets converge locally uniformly \wie to
$\int_0^{t\wedge1}s^{2j}\dd[S]_s$, and \cref{lem:closure} gives
\begin{equation}\label{eq:Mj-bracket}
  [M^j]_t=4^{-(j+1)}\int_0^{t\wedge1}s^{2j}\dd[S]_s\quad\text{\wie}
\end{equation}

\emph{Strong continuity} holds on every continuous price path. Integration by parts
gives $|I_j(t)|\le2S^*_1$ for all $j$, so
\[
  \sup_{t\ge0}\sum_{j>n}|M^j_t|^2\le4(S^*_1)^2\sum_{j>n}4^{-(j+1)}\xrightarrow[n\to\infty]{}0 .
\]
Thus $M$ is globally norm-continuous, also off the instantly enforceable sets used
to identify brackets. Summing~\eqref{eq:Mj-bracket} with
the identity $\sum_{j\ge0}4^{-(j+1)}s^{2j}=(4-s^2)^{-1}$ gives the trace
\begin{equation}\label{eq:trace-one}
  Q^M_t=\int_0^{t\wedge1}\frac{\dd[S]_s}{4-s^2}.
\end{equation}
On every good compact prefix the trace tails converge uniformly, since they are
bounded by the product of $[S]_{t\wedge1}$ and $\sum_{j>n}4^{-(j+1)}$.

\emph{A stopped version with explicit moments.} For $K>0$ let
$\tau_K=\inf\{t:|S_t|\ge K\}\wedge1$. Then $\sup_t\norm{M^{\tau_K}_t}^2\le4K^2/3$, and
by~\ref{F:equal}
\[
  \E\bigl([S]^{\tau_K}\bigr)=\E\bigl((S^{\tau_K})^2\bigr)\le K^2,\qquad
  \sum_{j\ge0}\E\bigl([M^j]^{\tau_K}\bigr)\le\frac{K^2}{3}.
\]
So \cref{prop:construct} also applies to the stopped family, with a quantitative
estimate for every coordinate tail. No reference probability is needed for these
continuity and superhedging estimates.

\subsection{A two-asset market with a prescribed clock}\label{subsec:clock}

To obtain a deterministic trace, consider a separate market on the same canonical
path space with the two basic assets
\[
  B_t(\omega)=\omega(t),\qquad \widetilde B_t(\omega)=B_t(\omega)^2-t .
\]
Let $W$ be Wiener measure, $\F^{\mathrm{raw}}_t$ the canonical filtration, $\Nn_W$ the
ideal of all subsets of $W$-null measurable sets, and
$\F_t=\bigcap_{v>t}(\F^{\mathrm{raw}}_v\vee\Nn_W)$. Both basic assets are continuous
local martingales under $W$, so \cref{prop:canonical} verifies \cref{ass:P} for this
market. Initial prices and capitals are deterministic; $\F_0$ may contain null
sets. Here $\M,\Cc,\E$ refer to the classes generated by $B$ and $\widetilde B$.

By~\ref{F:qv} and the second traded asset,
\[
  [B]-t=\widetilde B-(B^2-[B])\in\M .
\]
Its paths have locally finite variation \wie, so \cref{lem:fv} gives $[B]_t=t$ \wie
Instant enforcement is supplied by the market's own martingale class; Wiener measure
only verifies the assumptions and gives a probabilistic interpretation. The same
construction prescribes any deterministic continuous nondecreasing clock $a$ with
$a(0)=0$: use the assets $B$, $B^2-a$ and the law of Brownian motion run at time
$a(t)$; the finite-variation argument gives $[B]=a$ \wie

For the process~\eqref{eq:Ij} driven by $B$,~\eqref{eq:trace-one} becomes
\begin{equation}\label{eq:trace-clock}
  Q^M_t=\frac14\log\frac{2+(t\wedge1)}{2-(t\wedge1)}\quad\text{\wie},\qquad Q^M_1=\frac14\log3
\end{equation}
In this market the summability criterion~\eqref{eq:summable} holds without
spatial stopping: $\sum_j\E([M^j]^T)\le\frac14\log3$ for every $T$. \Cref{thm:hilbert}
therefore yields finite outer maximal moments of every positive order, governed by
the deterministic trace~\eqref{eq:trace-clock}.

\emph{The example is genuinely infinite-dimensional.} Under $W$ the terminal vector
is centered Gaussian with
\[
  \Cov_W(M^i_1,M^j_1)=\frac{2^{-(i+j+2)}}{i+j+1},\qquad i,j\ge0 .
\]
Every finite principal block is positive definite: its quadratic form at a nonzero
finite vector $(c_j)$ equals $\int_0^1\bigl(\sum_jc_j2^{-(j+1)}s^j\bigr)^2\dd s>0$. Thus
the covariance has infinite rank, although its trace is only $\frac14\log3$, and $M$
is not confined to any fixed finite-dimensional subspace.

\emph{Explicit truncated-variation bounds.} The prescribed clock also makes
\cref{thm:tv} explicit. For $D^c_t=c\,\TV^c(B,[0,t\wedge1])-(t\wedge1)$ and every $p>0$,
\[
  \E\bigl[((D^c)^*)^p\bigr]\le\kappa_p\Bigl(C_pc^p+\bigl(\tfrac34c^2\bigr)^p\Bigr).
\]
The same model thus carries both an infinite-dimensional martingale with
deterministic trace and explicit quantitative truncated-variation estimates.

\section{Scope and open questions}\label{sec:scope}

\paragraph{What is proved.} The upper theorem is an explicit superhedging statement
under continuous martingale-gain domination; it is not derived from inequalities
under probability laws. The reverse theorem requires an exact increasing
compensator, and \cref{rem:reverse-false} shows this is necessary. The Hilbert
theorem uses strong path continuity, which may be assumed or derived from the
summable coordinate-bracket criterion; basis independence means equality \wie for
any two fixed bases. The trace argument, the higher moments and the
continuous-integrand construction use \cref{ass:P} without right-continuity of the
filtration. Literal triviality of $\F_0$ is replaced by deterministic initial prices
and capitals. Every inequality is proved within the capital class of one fixed
market; in the prescribed-clock example the compensated square is included
explicitly as a traded security.

\paragraph{What is not claimed.} In the canonical model \cref{ass:P} is proved
through completion under reference local-martingale laws; this identifies neither
the completed and raw outer expectations nor instant blockability with polarity
(\cref{subsec:nonlinear}). The play operator and the moving-boundary Skorokhod map
are established deterministic tools; what is added here is the martingale error
decomposition, the bracket bound and the quantitative estimates for the process
outer expectation. Classical convergence of normalized truncated variation is known
\cite{LM13}, and the all-scale rate of \cref{cor:rate} is not claimed to be optimal.

\paragraph{Open questions.}
\begin{enumerate}[label=(\arabic*)]
\item Optimal BDG constants for the process outer expectation, in particular
  whether the blow-up of $C_p$ as $p\uparrow2$ in~\eqref{eq:hilbert-constants} can be
  removed.
\item A version for processes with jumps at exponents below one; by
  \cref{rem:hilbert-constants}(b), such a result needs additional structure.
\item Whether the class $\Cc$ coincides with the Shafer--Vovk class $\tC$, i.e.\
  whether the modification of~\cite{Lo23} changes the outer expectation.
\item The sharp rate in \cref{cor:rate}, and a common exceptional set for
  uncountable families of adaptive tolerances in \cref{sec:adaptive}.
\end{enumerate}

\section*{Acknowledgments}
The authors acknowledge the assistance of OpenAI's ChatGPT in developing proof strategies,
deriving and checking intermediate estimates, verifying references, and preparing the exposition.
Responsibility for the mathematical content and the final manuscript rests with the authors.


\end{document}